\documentclass[11pt]{amsart}

\usepackage{amsmath,amssymb,amsthm}
\usepackage{graphicx}
\usepackage{subfigure}
\usepackage{enumerate}
\usepackage{fullpage}
\usepackage{url}
\usepackage[hidelinks]{hyperref}
\usepackage[numbers]{natbib}

\newtheorem{theorem}{Theorem}
\newtheorem{cor}{Corollary}
\newtheorem{lem}{Lemma}[section]
\newtheorem{prop}{Proposition}

\newtheorem{remark}{Remark}

\title{Packings of ruled arcs and cylinders\\ around the unit sphere}

\author{Alexey Glazyrin}

\address{Alexey Glazyrin, School of Mathematical \& Statistical Sciences, The University of Texas Rio Grande Valley, Brownsville, TX 78520, USA}
\email{alexey.glazyrin@utrgv.edu}

\date{}


\begin{document}

\begin{abstract}
A ruled arc is an arc of a great circle in the unit sphere together with all lines going through the points of this arc orthogonally to the plane of the great circle. In this paper we study packings of ruled arcs, that is, families of ruled arcs such that lines of different arcs do not intersect. We prove that, for $t\to 0$, there are packings of at least $\left(\frac {\pi} 4-o(1)\right)\frac {\log (1/t)} t$ ruled arcs of length $t$. In particular, the total length of ruled arcs in a packing can be arbitrarily large. For the proof, we choose great circles randomly and use the theorem of Shearer on independent sets in triangle-free graphs. Then we apply packings of ruled arcs to packings of equal infinite circular cylinders tangent to the unit sphere. For the maximal common radius $R_N$ of $N$ cylinders in such a packing, we show that $R_N\geq\left(\frac {\pi} 8-o(1)\right)\frac {\log N} {N}$. This implies $NR_N\to\infty$. We also show that logarithmic upper bounds for ruled arcs and for cylinders are equivalent.
\end{abstract}

\maketitle

\section{Introduction}\label{sect:intro}

Let $A$ be an arc of a great circle in the unit sphere $\mathbb{S}^2\subset\mathbb{R}^3$. For each point of $A$, consider the line going through this point orthogonally to the plane of the great circle. We call these lines \textit{the rulings} of $A$ and we call the arc together with its rulings \textit{a ruled arc}. All rulings of $A$ are parallel to each other and tangent to the sphere. We say that a finite family of ruled arcs is a packing if rulings of different arcs do not intersect, where intersections are allowed only for rulings going through the endpoints of arcs (see Section \ref{sect:arcs} for the precise definition). In this paper we study how large packings of ruled arcs can be.

If all arcs belong to the same great circle, then ruled arcs form a packing if and only if the arcs do not overlap. Therefore, their total length is at most $2\pi$. For arcs from different great circles the total length can be larger. For example, there is a symmetric packing of $12$ ruled arcs of length $\frac {\pi} 3$ (see Proposition \ref{prop:tetra} and Figure \ref{fig:tetra}). It appears that there is no upper bound on the total length at all.

For $0<t<\pi$, denote by $M(t)$ the maximal number of ruled arcs in a packing of ruled arcs of length $t$. By taking arcs of the same great circle we get $M(t)\geq\left\lfloor\frac {2\pi} t\right\rfloor$. On the other hand, a simple area argument shows that $M(t)=O(t^{-2})$ (see Proposition \ref{prop:cap}). The main result of this paper is the following theorem.

\begin{theorem}\label{thm:arcs}
$$\liminf\limits_{t\to 0}\frac {t\,M(t)} {\log (1/t)}\geq \frac {\pi} 4.$$
In particular, the total length of ruled arcs in a packing can be arbitrarily large.
\end{theorem}

Packings of ruled arcs are closely connected to packings of cylinders. By a packing of cylinders we mean a finite family of infinite circular cylinders in $\mathbb{R}^3$ with non-overlapping interiors. We consider packings of cylinders of the same radius which are tangent externally to the unit sphere. For $N\geq 3$, denote by $R_N$ the maximal $R$ such that there is a packing of $N$ cylinders of radius $R$ tangent to $\mathbb{S}^2$. The maximum exists due to compactness (see \cite{G26}). For $r>0$, denote by $\mathcal{N}(r)$ the maximal number of cylinders in a packing of cylinders of radius $r$ tangent to $\mathbb{S}^2$. A cylinder of radius $r$ tangent to the sphere contains a cylinder of any smaller radius tangent to the sphere at the same point so $\mathcal{N}(r)\geq N$ if and only if $r\leq R_N$.

In 1990, Kuperberg \cite{K90} asked how many non-overlapping unit cylinders can touch a unit ball (see also \cite[Section 2.4]{BMP05}). He conjectured that the answer is 6, that is, $R_7<1$. Heppes and Szab\'o \cite{HS91} proved that $\mathcal{N}(1)\leq 8$ and then Bra\ss\ and Wenk \cite{BW00} proved that $\mathcal{N}(1)\leq 7$ by comparing areas on a larger concentric sphere. Their area argument was strengthened by Yard\i mc\i\ \cite{Y19}. Recently, Mati\'c and Radoi\v ci\'c \cite{MR26} confirmed the conjecture of Kuperberg. A short geometric proof of the conjecture and new upper bounds for $R_N$ for small $N$ were found in \cite{G26}.

The elementary lower bound for $R_N$ comes from parallel cylinders whose axes go through the vertices of a regular $N$-gon:
\begin{equation}\label{eq:parallel}
R_N\geq p_N=\frac {\sin(\pi/N)} {1-\sin(\pi/N)}=\frac {\pi+o(1)} {N}.
\end{equation}
This construction is not optimal in general. Ogievetsky and Shlosman \cite{OS21a} showed that $R_6\geq \frac {3+\sqrt{33}} 8$ and that $R_N>p_N$ for all even $N\geq 6$ (see \cite[Section 6]{OS21a}). Mati\'c, Radoi\v ci\'c, and Spomer \cite[Theorem 1.6]{MRS26} proved that $R_N\geq p_{N-1}$ for all $N\geq 10$. Moreover, their construction gives $R_N\geq p_{N-2}$ for all even $N\geq 40$ (see \cite[Section 5.5]{MRS26}). As for upper bounds, the area argument of Bra\ss\ and Wenk implies $R_N=O(N^{-2/3})$ (see \cite[Section 6]{S06} and \cite{G26}).

The question about the asymptotic behavior of $R_N$ was raised in \cite[Section 2.4]{BMP05}. Mati\'c, Radoi\v ci\'c, and Spomer \cite[Problem 13.3]{MRS26} posed the problem of finding the limit of $NR_N$ or showing that it does not exist. It was not even known whether $NR_N$ is bounded \cite{G26}. Using packings of ruled arcs we show that it is not.

\begin{theorem}\label{thm:cylinders}
$$\liminf\limits_{N\to\infty}\frac {NR_N} {\log N}\geq \frac {\pi} 8,\qquad \liminf\limits_{r\to 0}\frac {r\,\mathcal{N}(r)} {\log (1/r)}\geq \frac {\pi} 8.$$
In particular, $\lim\limits_{N\to\infty} NR_N=\infty$.
\end{theorem}

The connection between the two problems works in both directions. Any packing of equal cylinders tangent to the unit sphere defines a packing of ruled arcs of the same length (see Proposition \ref{prop:cyl-arcs}). Conversely, given a packing of ruled arcs of total length $w$, we can choose rulings of each arc with a small step and place a thin cylinder along each of them. This way we get approximately $\frac w {2r}$ cylinders of a small radius $r$ (see Theorem \ref{thm:sampling}). As a consequence, the limit of $NR_N$ is exactly one half of the supremum of total lengths over all packings of ruled arcs (see Corollary \ref{cor:limit}). This observation was our motivation for studying packings of ruled arcs. Together with Theorem \ref{thm:arcs}, it immediately implies that $NR_N\to\infty$. The logarithmic bound in Theorem \ref{thm:cylinders} requires packings of ruled arcs whose rulings are not too close to each other. We note that the constant in Theorem \ref{thm:cylinders} is one half of the constant in Theorem \ref{thm:arcs}, and any improvement of the former would immediately lead to an improvement of the latter by Proposition \ref{prop:cyl-arcs}.

We prove both theorems simultaneously. We take many random great circles and place short arcs uniformly on each of them. Then we consider the graph whose vertices are these ruled arcs and whose edges connect ruled arcs with intersecting or very close rulings. The key part of the proof is Lemma \ref{lem:random}, which implies that only a small portion of vertices belong to triangles of this graph. After removing these vertices we use the theorem of Shearer \cite{S83}, which provides a large independent set in a triangle-free graph. Similar graph-theoretic methods were used for sphere packings in high dimensions by Krivelevich, Litsyn, and Vardy \cite{KLV04} and by Campos, Jenssen, Michelen, and Sahasrabudhe \cite{CJMS23}.

We do not claim that the logarithmic order in Theorems \ref{thm:arcs} and \ref{thm:cylinders} is optimal. Recently, Vu-Le \cite{VL26} announced a power bound: for any $q>q_*=0.8777\ldots$ there is $c>0$ such that $R_N\geq cN^{-q}$ for all sufficiently large $N$, in particular, $R_N\geq cN^{-22/25}$. The announcement is accompanied by a formalization in Lean. By Proposition \ref{prop:cyl-arcs}, such a bound would also imply $M(t)\geq ct^{-25/22}$ for all sufficiently small $t$. The approach of \cite{VL26} is different from ours: the construction is explicit and uses sets of integers such that no two of them differ by a cube. See also the note at the end of the paper. In Corollary \ref{cor:growth} we show that a logarithmic upper bound for $M(t)$ is equivalent to a logarithmic upper bound for $\mathcal{N}(r)$ and compare the constants in logarithmic lower bounds.

The paper is organized as follows. In Section \ref{sect:arcs} we define packings of ruled arcs, explain when two ruled arcs overlap, and give first bounds and examples. In Section \ref{sect:cyl} we establish the connection between packings of ruled arcs and packings of cylinders. Section \ref{sect:transfer} is devoted to the quantitative version of this connection for arbitrary packings of ruled arcs of the same length. In Section \ref{sect:random} we study compositions of isometries of great circles and prove the key lemma. In Section \ref{sect:proofs} we describe the random construction and prove Theorems \ref{thm:arcs} and \ref{thm:cylinders}.

\section{Packings of ruled arcs}\label{sect:arcs}

For a unit vector $v$, denote by $C_v$ the great circle $\{x\in\mathbb{S}^2: x\cdot v=0\}$. Clearly, $C_v=C_{-v}$. By an arc we always mean a closed arc of a great circle whose length is positive and less than $2\pi$. For an arc $A\subset C_v$, its \textit{rulings} are the lines $p+\mathbb{R}v$ for all $p\in A$. By \textit{a ruled arc} we mean an arc together with its rulings. With a small abuse of notation, we identify a ruled arc with its arc. In particular, we use the same letter for both of them and write $A\subset C_v$ for a ruled arc whose arc belongs to $C_v$, although the rulings are not subsets of $C_v$. By the points, the endpoints, the center, and the length of a ruled arc we mean the points, the endpoints, the center, and the length of its arc.

Denote by $A^{\circ}$ the arc $A$ without its endpoints. We say that ruled arcs $A$ and $B$ do not overlap if no ruling of $A^{\circ}$ intersects a ruling of $B^{\circ}$. By \textit{a packing of ruled arcs} we mean a finite family of pairwise non-overlapping ruled arcs. We call a packing \textit{strict} if no two rulings of different arcs intersect, including the rulings going through the endpoints. If we slightly shorten all arcs from both ends, then any packing becomes strict and the total length of its arcs decreases by an arbitrarily small number.

The following two lemmas describe intersections of rulings.

\begin{lem}\label{lem:maps}
Let $v$ and $w$ be non-parallel unit vectors. Then there are two isometries from $C_v$ to $C_w$ such that, for any $p\in C_v$ and $q\in C_w$, the lines $p+\mathbb{R}v$ and $q+\mathbb{R}w$ intersect if and only if $q$ is the image of $p$ under one of these isometries. For any orientations of $C_v$ and $C_w$, one of the isometries preserves orientation and the other one reverses it. The two isometries are the restrictions to $C_v$ of the reflections of $\mathbb{R}^3$ in the planes orthogonal to $v+w$ and $v-w$.
\end{lem}

\begin{proof}
Let $n$ be a unit vector orthogonal to both $v$ and $w$. The lines $p+\mathbb{R}v$ and $q+\mathbb{R}w$ are orthogonal to $n$ so they lie in the planes $\{z:z\cdot n=p\cdot n\}$ and $\{z:z\cdot n=q\cdot n\}$, respectively. If $p\cdot n\neq q\cdot n$, these planes are parallel and different so the lines do not intersect. If $p\cdot n=q\cdot n$, the lines lie in the same plane and they are not parallel so they intersect. Therefore, the lines intersect if and only if $p\cdot n=q\cdot n$.

The vector $n$ belongs to both $C_v$ and $C_w$. For fixed orientations of the circles, denote by $\theta$ and $\phi$ the oriented angles from $n$ to $p$ and from $n$ to $q$, respectively. Then the condition above is equivalent to $\cos\theta=\cos\phi$, that is, to $\phi=\pm\theta$. Both choices of the sign define isometries, one of them preserves orientation and the other one reverses it.

Let $S$ be the reflection in the plane orthogonal to $v+w$. Since $|v|=|w|$, it takes $v$ to $-w$. Hence $S$ maps the plane of $C_v$ to the plane of $C_w$ and $S(C_v)=C_w$. The vector $n$ is orthogonal to $v+w$ so $S(n)=n$ and $S(p)\cdot n=p\cdot n$ for all $p\in C_v$. This means that the restriction of $S$ to $C_v$ is one of the two isometries. The same is true for the reflection $S'$ in the plane orthogonal to $v-w$. The composition $S'S$ of reflections in two different planes is a rotation of $\mathbb{R}^3$ different from the identity so it cannot be identical on the plane of $C_v$. Hence the restrictions of $S$ and $S'$ to $C_v$ are different.
\end{proof}

Note that the points $n$ and $-n$ from this proof are precisely the intersection points of the great circles $C_v$ and $C_w$.

\begin{lem}\label{lem:overlap}
Let $A\subset C_v$ and $B\subset C_w$ be ruled arcs of length $t<\pi$, where $v$ and $w$ are non-parallel, and let $n$ be one of the two intersection points of $C_v$ and $C_w$. Denote by $a$ and $b$ the spherical distances from $n$ to the centers of $A$ and $B$, respectively. Then $A$ and $B$ do not overlap if and only if $|a-b|\geq t$. No ruling of $A$ intersects a ruling of $B$ if and only if $|a-b|>t$.
\end{lem}

\begin{proof}
Without loss of generality, $a\leq b$. The arc $A$ is shorter than $\pi$ so it contains at most one of the points $n$ and $-n$. Hence the set of spherical distances from $n$ to the points of $A$ is the segment
\begin{equation}\label{eq:segment}
\left[\max\left\{0, a-\frac t 2\right\}, \min\left\{\pi, a+\frac t 2\right\}\right]
\end{equation}
and we have a similar segment for $B$. By the proof of Lemma \ref{lem:maps}, the ruling through $p\in A$ intersects the ruling through $q\in B$ if and only if $p\cdot n=q\cdot n$, that is, $p$ and $q$ are at the same distance from $n$. Therefore, no two rulings intersect if and only if the two segments are disjoint. Since $a+\frac t 2>0$ and $b-\frac t 2<\pi$, this happens if and only if $a+\frac t 2<b-\frac t 2$. The same argument for the arcs without endpoints shows that $A$ and $B$ do not overlap if and only if $a+\frac t 2\leq b-\frac t 2$.
\end{proof}

For two ruled arcs of length $t<\pi$ from the same great circle, the statement of Lemma \ref{lem:overlap} is clearly true if we use the spherical distance between their centers instead of $|a-b|$.

As in the introduction, for $0<t<\pi$, we denote by $M(t)$ the maximal number of ruled arcs in a packing of ruled arcs of length $t$. The following proposition shows, in particular, that this number is finite.

\begin{prop}\label{prop:cap}
For $0<t<\pi$,
$$M(t)\leq\frac {2} {1-\cos (t/2)}=\frac {16+o(1)} {t^2}.$$
\end{prop}

\begin{proof}
By the triangle inequality, the value of $|a-b|$ in Lemma \ref{lem:overlap} is not greater than the spherical distance between the centers of $A$ and $B$. Therefore, the centers of ruled arcs in a packing are at spherical distance at least $t$ from each other and the open spherical caps of angular radius $t/2$ with these centers do not intersect. The area of each cap is $2\pi(1-\cos(t/2))$ and the area of the sphere is $4\pi$.
\end{proof}

\begin{figure}[ht]
\centering
\includegraphics[width=0.42\textwidth]{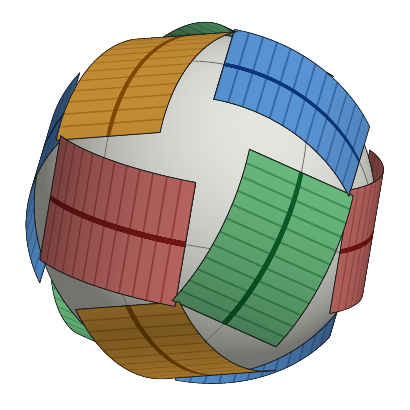}
\caption{The packing of $12$ ruled arcs of length $\frac {\pi} 3$ from Proposition \ref{prop:tetra}. For each ruled arc, only short segments of its rulings are shown. Ruled arcs of the same great circle have the same color.}
\label{fig:tetra}
\end{figure}

We finish this section with an example of a packing of ruled arcs whose total length is twice as large as the length of a great circle (see Figure \ref{fig:tetra}).

\begin{prop}\label{prop:tetra}
There is a packing of $12$ ruled arcs of length $\frac {\pi} 3$.
\end{prop}

\begin{proof}
Let $E$ consist of the vectors $(1,1,1)$, $(1,-1,-1)$, $(-1,1,-1)$, $(-1,-1,1)$ and let $F$ consist of the vectors $(1,-1,0)$, $(0,1,-1)$, $(-1,0,1)$. For $e\in E$ and $f\in F$, consider the ruled arc of length $\frac {\pi} 3$ with center $p=\frac 1 {\sqrt{2}}(e_1f_1,e_2f_2,e_3f_3)$ in the great circle orthogonal to $e$. The center belongs to this great circle because $p\cdot e=\frac 1 {\sqrt{2}}(f_1+f_2+f_3)=0$.

For a fixed $e$, the three centers are at spherical distance $\frac {2\pi} 3$ from each other so these ruled arcs do not overlap. The whole configuration is invariant under the rotation group of the regular tetrahedron with the set of vertices $E$, and this group acts transitively on ordered pairs of vertices. Hence it is sufficient to consider the vectors $(1,1,1)$ and $(1,-1,-1)$. Both of them are orthogonal to $n=\frac 1 {\sqrt{2}} (0,1,-1)$. The spherical distances from $n$ to the centers of ruled arcs are $\frac {2\pi} 3, 0, \frac {2\pi} 3$ for the first vector and $\frac {\pi} 3, \pi, \frac {\pi} 3$ for the second vector. The difference between a number from the first triple and a number from the second triple is always $\pm\frac {\pi} 3$ or $\pm\pi$ so the ruled arcs do not overlap by Lemma \ref{lem:overlap}.
\end{proof}

The rulings going through the centers of these $12$ ruled arcs belong to a family of configurations studied by Ogievetsky and Shlosman \cite{OS21b}. Consider the regular octahedron whose edges are tangent to the unit sphere and rotate the line containing each edge around the axis connecting $0$ with the point of tangency. If all rotations are by the angle $\arctan\frac 1 {\sqrt{2}}$ in the same direction, then, up to a reflection, we get the $12$ rulings above.

\section{Ruled arcs and cylinders}\label{sect:cyl}

For $p\in\mathbb{S}^2$ and a unit vector $v$ orthogonal to $p$, denote by $Z_r(p,v)$ the cylinder of radius $r$ with the axis $(1+r)p+\mathbb{R}v$. Any cylinder of radius $r$ tangent to $\mathbb{S}^2$ can be represented this way. Two cylinders of radius $r$ do not overlap if and only if the distance between their axes is at least $2r$. The axis of $Z_r(p,v)$ is the image of the line $p+\mathbb{R}v$ under the homothety with center $0$ and coefficient $1+r$. Therefore, the distance between the axes of $Z_r(p,v)$ and $Z_r(q,w)$ is $1+r$ times larger than the distance between the lines $p+\mathbb{R}v$ and $q+\mathbb{R}w$.

Let $\alpha(r)=\arcsin \frac r {1+r}$. We will use that $\alpha(r)\sim r$ when $r\to 0$ and that $\alpha(r)<r$ for all $r>0$.

\begin{prop}\label{prop:cyl-arcs}
Assume cylinders $Z_r(p_i,v_i)$, $1\leq i\leq N$, form a packing. Then the ruled arcs $A_i\subset C_{v_i}$, $1\leq i\leq N$, with centers $p_i$ and length $2\alpha(r)$ form a packing. In particular, $\mathcal{N}(r)\leq M(2\alpha(r))$.
\end{prop}

\begin{figure}[ht]
\centering
\includegraphics{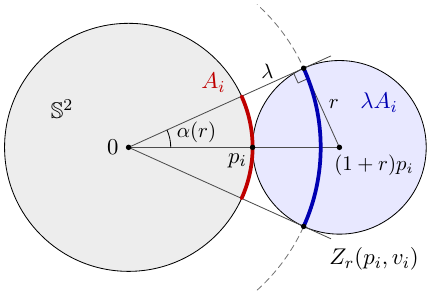}
\caption{The section of the sphere, the cylinder $Z_r(p_i,v_i)$, and the ruled arc $A_i$ by the plane through $0$ orthogonal to $v_i$. The rulings of $A_i$ are orthogonal to this plane. The homothety with coefficient $\lambda$ maps them to the lines through the points of $\lambda A_i$.}
\label{fig:cyl-arc}
\end{figure}

\begin{proof}
Let $\lambda=\sqrt{1+2r}$ so that $\cos\alpha(r)=\frac {\lambda} {1+r}$ (see Figure \ref{fig:cyl-arc}). For any $q\in A_i$, $q\cdot p_i\geq\cos\alpha(r)$. The square of the distance from any point of the line $\lambda q+\mathbb{R}v_i$ to the axis of $Z_r(p_i,v_i)$ is
$$|\lambda q-(1+r)p_i|^2=\lambda^2+(1+r)^2-2\lambda(1+r)\,q\cdot p_i\leq (1+r)^2-\lambda^2=r^2$$
and the inequality is strict for $q\in A_i^{\circ}$. This means that the homothety with center $0$ and coefficient $\lambda$ maps all rulings of $A_i^{\circ}$ into the interior of the cylinder $Z_r(p_i,v_i)$. Note that $\lambda$ is the same for all cylinders. If two ruled arcs overlapped, then the interiors of the corresponding cylinders would have a common point.
\end{proof}

\begin{remark}
The converse statement is not true. For example, consider the cylinders of radius $2$ with the axes $(3,0,0)+\mathbb{R}(0,0,1)$ and $(0,0,3)+\mathbb{R}(0,1,0)$. The distance between the axes is $3$ so the cylinders overlap. On the other hand, the first coordinate is at least $\frac {\sqrt{5}} 3$ on all rulings of the first ruled arc and at most $\frac 2 3$ on all rulings of the second ruled arc so these rulings do not intersect.

It is also important that all radii are the same. The cylinders of radii $9$ and $1$ with the axes $(10,0,0)+\mathbb{R}(0,0,1)$ and $(0,2,0)+\mathbb{R}(0,0,1)$ do not overlap because the distance between the axes is $\sqrt{104}>10$. However, the centers of the corresponding arcs are at distance $\frac {\pi} 2$ and the sum of their half-lengths is $\alpha(9)+\alpha(1)=\arcsin \frac 9 {10}+\frac {\pi} 6>\frac {\pi} 2$ so these arcs do overlap.
\end{remark}

\begin{figure}[ht]
\centering
\subfigure[]{\raisebox{4mm}{\includegraphics{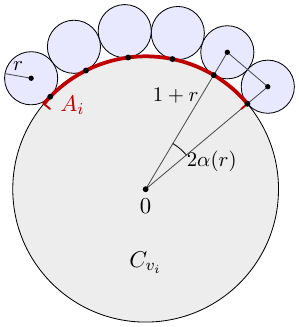}}}\hspace{12mm}
\subfigure[]{\includegraphics[width=0.42\textwidth]{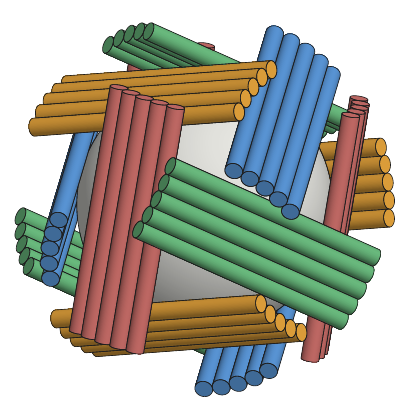}}
\caption{(a) The cylinders from the proof of Lemma \ref{lem:sampling} for one ruled arc: the section by the plane of its great circle. The rulings and the cylinders are orthogonal to this plane. (b) The packing of $60$ cylinders of radius $0.0705\ldots$ obtained from the packing of ruled arcs in Figure \ref{fig:tetra} (see Section \ref{sect:transfer}). Only parts of the cylinders are shown.}
\label{fig:sampling}
\end{figure}

The following lemma shows how to construct packings of cylinders from ruled arcs whose rulings are sufficiently far from each other (see Figure \ref{fig:sampling}).

\begin{lem}\label{lem:sampling}
Let $r>0$ and let $A_i\subset C_{v_i}$, $1\leq i\leq k$, be ruled arcs of lengths $w_i\leq 2\pi-2\alpha(r)$. Assume that the distance between any two rulings of different arcs is at least $\frac {2r} {1+r}$. Then
$$\mathcal{N}(r)\geq \sum\limits_{i=1}^k \left(1+\left\lfloor\frac {w_i} {2\alpha(r)}\right\rfloor\right).$$
\end{lem}

\begin{proof}
On each arc $A_i$, we choose $1+\left\lfloor\frac {w_i} {2\alpha(r)}\right\rfloor$ points so that the length of the arc between any two consecutive points is $2\alpha(r)$. For each chosen point $p$, take the cylinder $Z_r(p,v_i)$.

Since $w_i\leq 2\pi-2\alpha(r)$, the spherical distance between any two chosen points of $A_i$ is at least $2\alpha(r)$. The rulings through these points are parallel so the distance between them is at least $2\sin\alpha(r)=\frac {2r} {1+r}$. By the condition of the lemma, the same bound holds for rulings through chosen points of different arcs. The distance between the axes of the corresponding cylinders is $1+r$ times larger so it is at least $2r$. Therefore, all these cylinders form a packing.
\end{proof}

\begin{theorem}\label{thm:sampling}
Assume there is a strict packing of ruled arcs of lengths $w_1,\ldots,w_k$ and let $w=w_1+\ldots+w_k$. Then for all sufficiently small $r$,
\begin{equation}\label{eq:sampling}
\mathcal{N}(r)\geq \sum\limits_{i=1}^k \left(1+\left\lfloor\frac {w_i} {2\alpha(r)}\right\rfloor\right)\geq \frac w {2\alpha(r)}
\end{equation}
and $NR_N\geq \frac w 2$ for all sufficiently large $N$. If the packing is not strict, then
$$\liminf\limits_{r\to 0} r\,\mathcal{N}(r)\geq \frac w 2, \qquad \liminf\limits_{N\to\infty} NR_N\geq \frac w 2.$$
\end{theorem}

\begin{proof}
Let $A_i\subset C_{v_i}$, $1\leq i\leq k$, be the ruled arcs of a strict packing. For $i\neq j$, the distance between the rulings $p+\mathbb{R}v_i$ and $q+\mathbb{R}v_j$ depends continuously on $p\in A_i$ and $q\in A_j$ and is always positive. By compactness, there is $c>0$ such that the distance between any two rulings of different arcs is at least $c$. If $r$ is sufficiently small, then $\frac {2r} {1+r}\leq c$ and $w_i\leq 2\pi-2\alpha(r)$ for all $i$ so the first inequality in (\ref{eq:sampling}) follows from Lemma \ref{lem:sampling}. The second inequality is true because $1+\lfloor z\rfloor>z$ for any real $z$.

For the second part, take $r=\frac w {2N}$. Since $\alpha(r)<r$, inequality (\ref{eq:sampling}) implies $\mathcal{N}(r)>\frac {w} {2r}=N$ for all sufficiently large $N$. Hence $R_N\geq r$.

If the packing is not strict, we shorten all arcs and get a strict packing whose total length is arbitrarily close to $w$. The required bounds follow from the strict case.
\end{proof}

We could also define a ruled arc for the whole great circle. Its rulings intersect rulings of all other ruled arcs and the corresponding packing of cylinders is just the parallel construction (\ref{eq:parallel}).

\begin{cor}\label{cor:limit}
Let $W$ be the supremum of total lengths over all packings of ruled arcs, $W\in(0,\infty]$. Then
$$\lim\limits_{N\to\infty} NR_N=\lim\limits_{r\to 0} r\,\mathcal{N}(r)=\sup\limits_{r>0}\, \mathcal{N}(r)\alpha(r)=\frac W 2.$$
\end{cor}

\begin{proof}
By Proposition \ref{prop:cyl-arcs}, $\mathcal{N}(r)\alpha(r)\leq \frac W 2$ for all $r>0$. By Theorem \ref{thm:sampling}, $\liminf\limits_{r\to 0} r\,\mathcal{N}(r)\geq \frac W 2$. Since $\alpha(r)\sim r$, both $r\,\mathcal{N}(r)$ and $\mathcal{N}(r)\alpha(r)$ converge to $\frac W 2$ and $\frac W 2$ is the supremum of $\mathcal{N}(r)\alpha(r)$.

By Theorem \ref{thm:sampling}, $\liminf\limits_{N\to\infty} NR_N\geq \frac W 2$ as well. On the other hand, $\mathcal{N}(r)$ is finite for each $r$ due to Propositions \ref{prop:cap} and \ref{prop:cyl-arcs} so $R_N\to 0$ when $N\to\infty$. Since $N\leq\mathcal{N}(R_N)$, we get $NR_N\leq R_N\mathcal{N}(R_N)$, where the right hand side converges to $\frac W 2$.
\end{proof}

Corollary \ref{cor:limit} was the starting point of this work. It shows that the limit of $NR_N$ exists, finite or infinite, and reduces the problem from \cite{MRS26} to a question about ruled arcs which has no parameters: how large can the total length of ruled arcs in a packing be? In particular, $NR_N$ is bounded if and only if this total length is bounded. Theorem \ref{thm:arcs} means that $W=\infty$.

We note that even simple packings improve the constant $\pi$ given by the parallel construction. If there is a packing of $k$ cylinders of radius $r_0$ tangent to the unit sphere, then Proposition \ref{prop:cyl-arcs} and Theorem \ref{thm:sampling} imply
$$\liminf\limits_{N\to\infty} NR_N\geq k\alpha(r_0).$$
For the packing of six cylinders of radius $\frac {3+\sqrt{33}} 8$ from \cite{OS21a}, the right hand side is $6\arcsin\sqrt{\frac 3 {11}}=3.2968\ldots$. For the packing of $10$ cylinders of radius $p_9$ from \cite{MRS26}, it is $\frac {10\pi} 9$. The packing of ruled arcs from Proposition \ref{prop:tetra} gives $\liminf\limits_{N\to\infty} NR_N\geq 2\pi$.

\section{Quantitative version}\label{sect:transfer}

Theorem \ref{thm:sampling} does not explain how small $r$ must be for a given packing of ruled arcs. In this section we find an explicit condition for packings of ruled arcs of the same length and compare the orders of growth of $M$ and $\mathcal{N}$.

\begin{lem}\label{lem:clearance}
Consider a packing of ruled arcs of length $t<\pi$. For $0<s<t$, replace each arc of this packing by the arc of length $s$ with the same center. Then the distance between any two rulings of different new arcs is at least $2\sin^2 \frac {t-s} 2$.
\end{lem}

\begin{proof}
Let $A$ and $B$ be two ruled arcs of the initial packing and let $x$ and $y$ be points of the corresponding new arcs. Assume first that $A$ and $B$ belong to different great circles and $n$ is one of the intersection points of these circles. Denote by $\theta$ and $\phi$ the spherical distances from $n$ to $x$ and $y$, respectively. Without loss of generality, $\theta\leq\phi$. By Lemma \ref{lem:overlap}, the distances from $n$ to the centers of $A$ and $B$ differ by at least $t$ so, using (\ref{eq:segment}) for arcs of length $s$, we get $\phi-\theta\geq t-s$. The vector $n$ is orthogonal to the rulings of both arcs so the distance between the rulings through $x$ and $y$ is
\begin{equation}\label{eq:distance}
|x\cdot n-y\cdot n|=\cos\theta-\cos\phi=2\sin\frac {\phi-\theta} 2 \sin\frac {\phi+\theta} 2.
\end{equation}
Since $\frac {t-s} 2\leq\frac {\phi-\theta} 2\leq\frac {\pi} 2$ and $\frac {\phi+\theta} 2$ belongs to the segment $\left[\frac {\phi-\theta} 2, \pi - \frac {\phi-\theta} 2\right]$, both sines are at least $\sin\frac {t-s} 2$.

If $A$ and $B$ belong to the same great circle, then the spherical distance between $x$ and $y$ is at least $t-s$ and the distance between the rulings is at least $2\sin\frac {t-s} 2\geq 2\sin^2\frac {t-s} 2$.
\end{proof}

\begin{theorem}\label{thm:transfer}
Let $0<s<t<\pi$ and $0<r\leq\tan^2\frac {t-s} 2$. If there is a packing of $K$ ruled arcs of length $t$, then
$$\mathcal{N}(r)\geq K\left(1+\left\lfloor\frac s {2\alpha(r)}\right\rfloor\right).$$
\end{theorem}

\begin{proof}
We replace each arc by the arc of length $s$ with the same center. By Lemma \ref{lem:clearance}, the distance between any two rulings of different new arcs is at least $2\sin^2\frac {t-s} 2$. The condition on $r$ is equivalent to $\frac r {1+r}\leq\sin^2\frac {t-s} 2$ so this distance is at least $\frac {2r} {1+r}$. Since $s<\pi<2\pi-2\alpha(r)$, the required inequality follows from Lemma \ref{lem:sampling}.
\end{proof}

For example, consider the packing of $12$ ruled arcs of length $\frac {\pi} 3$ from Proposition \ref{prop:tetra}. For a positive integer $k$, the equation $r=\tan^2\left(\frac {\pi} 6-k\alpha(r)\right)$ has a unique solution $r_k$ such that $k\alpha(r_k)<\frac {\pi} 6$. Theorem \ref{thm:transfer} with $s=2k\alpha(r_k)$ gives a packing of $12(k+1)$ cylinders of radius $r_k$. In particular, $R_{24}\geq r_1=0.1625\ldots$ and $R_{60}\geq r_4=0.0705\ldots$ (see Figure \ref{fig:sampling}). For comparison, the bounds from \cite{MRS26} mentioned in the introduction give $R_{24}\geq p_{23}=0.1576\ldots$ and $R_{60}\geq p_{58}=0.0572\ldots$.

Taking a packing of $M(t)$ ruled arcs and $s=(1-\lambda)t$ with $0<\lambda<1$ in Theorem \ref{thm:transfer} and using $\alpha(r)<r$ we get
\begin{equation}\label{eq:half}
\mathcal{N}(\rho_{\lambda}(t))\geq\frac {(1-\lambda)\,t} {2\rho_{\lambda}(t)}\, M(t), \text{ where }\rho_{\lambda}(t)=\tan^2\frac {\lambda t} 2\sim \frac {\lambda^2t^2} {4}.
\end{equation}
This inequality together with $\mathcal{N}(r)\leq M(2\alpha(r))$ allows us to compare $M$ and $\mathcal{N}$. For the orders of growth, the choice of $\lambda$ is not important and we will use $\lambda=\frac 1 2$, that is, $s=\frac t 2$. For constants, the best choice depends on the growth of $M$. If $M(t)$ is of order $t^{-a}$ for $a>1$, then, for a given value of $\rho_{\lambda}(t)$, the right hand side of (\ref{eq:half}) is approximately proportional to $(1-\lambda)\lambda^{a-1}$, which is maximal for $\lambda=\frac {a-1} a$. Therefore, $s=\frac t 2$ is the best choice only for the largest possible order $a=2$, and for $a=1$ it is better to take $s$ close to $t$. We use this observation in the last part of the following corollary. All asymptotic notation below is for $t\to 0$ and $r\to 0$.

\begin{cor}\label{cor:growth}
The following statements hold.

\begin{enumerate}[(i)]

\item\label{it:1} If $M(t)=O(t^{-a})$, then $\mathcal{N}(r)=O(r^{-a})$. If $\mathcal{N}(r)=O(r^{-b})$, then $M(t)=O(t^{1-2b})$.

\item\label{it:2} If $M(t)=\Omega(t^{-1-\gamma})$ for $\gamma\geq 0$, then $\mathcal{N}(r)=\Omega(r^{-1-\gamma/2})$.

\item\label{it:3} For any fixed $q\geq 0$, $M(t)=O\left(\frac {\log^q(1/t)} t\right)$ if and only if $\mathcal{N}(r)=O\left(\frac {\log^q(1/r)} r\right)$.

\item\label{it:4} Let
$$c_M=\liminf\limits_{t\to 0}\frac {t\,M(t)} {\log (1/t)},\qquad c_{\mathcal{N}}=\liminf\limits_{r\to 0}\frac {r\,\mathcal{N}(r)} {\log (1/r)},\qquad c_R=\liminf\limits_{N\to\infty}\frac {NR_N} {\log N},$$
where infinite values are allowed. Then
$$\frac {c_M} 4\leq c_{\mathcal{N}}=c_R\leq \frac {c_M} 2.$$

\end{enumerate}
\end{cor}

\begin{proof}
All upper bounds for $\mathcal{N}(r)$ in (\ref{it:1}) and (\ref{it:3}) follow from Proposition \ref{prop:cyl-arcs} because $\alpha(r)\sim r$. For the remaining statements of (\ref{it:1})--(\ref{it:3}) we use (\ref{eq:half}) with $\lambda=\frac 1 2$. The function $\rho_{1/2}(t)$ is continuous and increasing so any sufficiently small $r$ can be represented as $\rho_{1/2}(t)$. The upper bounds for $M(t)$ follow from $M(t)\leq\frac {4\rho_{1/2}(t)} t\, \mathcal{N}(\rho_{1/2}(t))$, where $\frac {4\rho_{1/2}(t)} t\sim \frac t 4$. For (\ref{it:3}), we also note that $\log \frac 1 {\rho_{1/2}(t)}\sim 2\log \frac 1 t$.

Now we prove (\ref{it:4}). By Proposition \ref{prop:cyl-arcs}, $\mathcal{N}(r)\leq M(t)$ for $t=2\alpha(r)$. When $r\to 0$, we have $t\sim 2r$, $\log\frac 1 t\sim\log\frac 1 r$, and $t$ takes all sufficiently small values. Hence $c_{\mathcal{N}}\leq\frac {c_M} 2$. For the lower bound, fix $\lambda\in(0,1)$. By (\ref{eq:half}), for $r=\rho_{\lambda}(t)$,
$$\frac {r\,\mathcal{N}(r)} {\log (1/r)}\geq\frac {1-\lambda} 2\cdot\frac {t\,M(t)} {\log (1/r)},$$
where $\log\frac 1 r\sim 2\log\frac 1 t$ and $r$ takes all sufficiently small values. Hence $c_{\mathcal{N}}\geq\frac {1-\lambda} 4\, c_M$ for all $\lambda\in(0,1)$ and $c_{\mathcal{N}}\geq\frac {c_M} 4$.

It remains to show that $c_R=c_{\mathcal{N}}$. If $c_{\mathcal{N}}>0$, let $0<c<c'<c_{\mathcal{N}}$ and $r=\frac {c\log N} N$. Then $\log\frac 1 r\sim\log N$ and, for all sufficiently large $N$,
$$\mathcal{N}(r)\geq\frac {c'\log (1/r)} r=\left(\frac {c'} {c}+o(1)\right)N> N.$$
Therefore, $R_N\geq \frac {c\log N} N$ for all sufficiently large $N$ so $c_R\geq c$. Since $c$ can be arbitrarily close to $c_{\mathcal{N}}$, we get $c_R\geq c_{\mathcal{N}}$.

Conversely, for a small $r$, let $N=\mathcal{N}(r)$. Then $R_{N+1}<r$. The parallel construction with $\left\lfloor\frac {\pi} {\alpha(r)}\right\rfloor$ cylinders shows that $N+1>\frac {\pi} {\alpha(r)}>\frac 1 r$. Therefore,
$$\frac {r\,\mathcal{N}(r)} {\log (1/r)}>\frac {NR_{N+1}} {\log (N+1)}=\frac N {N+1}\cdot\frac {(N+1)R_{N+1}} {\log (N+1)}.$$
Since $N\to\infty$ when $r\to 0$, we get $c_{\mathcal{N}}\geq c_R$.
\end{proof}

We note that if the bound announced in \cite{VL26} holds, then none of the upper bounds in (\ref{it:3}) is true and all three constants in (\ref{it:4}) are infinite.

The known upper bound $\mathcal{N}(r)=O(r^{-3/2})$ implies only $M(t)=O(t^{-2})$, which has the same order as the bound in Proposition \ref{prop:cap}. On the other hand, any bound $M(t)=O(t^{-a})$ with $a<\frac 3 2$ would improve the upper bound for cylinders.

In terms of Corollary \ref{cor:growth}, Theorem \ref{thm:arcs} states that $c_M\geq\frac {\pi} 4$ and Theorem \ref{thm:cylinders} states that $c_{\mathcal{N}}=c_R\geq\frac {\pi} 8$. Note that Theorem \ref{thm:arcs} and Corollary \ref{cor:growth} give only $c_{\mathcal{N}}\geq\frac {\pi} {16}$. The reason is that the rulings of different arcs in an arbitrary packing of ruled arcs of length $t$ can be at distance of order $t^2$ even after shortening the arcs, and this forces the radius of cylinders to be of order $t^2$. In the packings constructed in Section \ref{sect:proofs}, these distances are almost of order $t$. On the other hand, the inequality $c_{\mathcal{N}}\leq\frac {c_M} 2$ shows that any improvement of the constant in Theorem \ref{thm:cylinders} would also improve the constant in Theorem \ref{thm:arcs}.

\section{Compositions of isometries}\label{sect:random}

In this section we prepare the tools for estimating the number of triples of ruled arcs whose rulings are pairwise close to each other. We start with a version of Lemma \ref{lem:overlap} for close rulings.

\begin{lem}\label{lem:close}
Let $A\subset C_u$ and $B\subset C_v$ be ruled arcs of length $s$ with centers $p$ and $q$, respectively, where $u$ and $v$ are non-parallel. Let $x$ be the spherical distance from $p$ to $C_u\cap C_v$, that is, to the closest of the two intersection points. Assume $x\geq s$ and the distance between some ruling of $A$ and some ruling of $B$ is less than $2r$. Then for one of the two isometries $T:C_u\to C_v$ from Lemma \ref{lem:maps}, the spherical distance between $T(p)$ and $q$ is less than $s+\frac {20r} x$.
\end{lem}

\begin{proof}
Let $n$ be one of the points of $C_u\cap C_v$ and let $a$ and $b$ be the spherical distances from $n$ to $p$ and $q$, respectively. By the proof of Lemma \ref{lem:maps}, for one of the two isometries the distance between $T(p)$ and $q$ is $|a-b|$. Denote by $\theta$ and $\phi$ the spherical distances from $n$ to the points of $A$ and $B$ defining the two close rulings. Then $|a-b|\leq |\theta-\phi|+s$.

Since $a\in [x,\pi-x]$ and $|a-\theta|\leq\frac s 2\leq\frac x 2$, we have $\theta\in\left[\frac x 2,\pi-\frac x 2\right]$ and $\frac {\theta+\phi} 2\in\left[\frac x 4,\pi-\frac x 4\right]$. Using (\ref{eq:distance}) and the inequality $\sin z\geq\frac {2z} {\pi}$ for $z\in\left[0,\frac {\pi} 2\right]$ we get
$$2r>2\sin\frac {|\theta-\phi|} 2\sin\frac {\theta+\phi} 2\geq 2\cdot\frac {|\theta-\phi|} {\pi}\cdot\frac x {2\pi}.$$
Hence $|\theta-\phi|<\frac {2\pi^2r} x<\frac {20r} x$.
\end{proof}

Now we need to understand compositions of isometries from Lemma \ref{lem:maps}.

\begin{lem}\label{lem:cycle}
Let $v_1$, $v_2$, $v_3$ be linearly independent unit vectors. Consider all $8$ compositions $C_{v_1}\to C_{v_2}\to C_{v_3}\to C_{v_1}$ of isometries from Lemma \ref{lem:maps}. Four of them are reflections of $C_{v_1}$ and the other four are rotations of $C_{v_1}$ by angles $\psi\in[0,\pi]$ (in one of the two directions) such that
$$\psi\geq\frac 1 2 |\det(v_1,v_2,v_3)|.$$
\end{lem}

\begin{proof}
For a non-zero vector $e$, denote by $S_e$ the reflection of $\mathbb{R}^3$ in the plane orthogonal to $e$, that is, $S_e(x)=x-\frac {2\,x\cdot e} {e\cdot e}\,e$. By Lemma \ref{lem:maps}, the $8$ compositions are the restrictions to $C_{v_1}$ of the maps
$$g=S_{v_3+\sigma_3v_1}\,S_{v_2+\sigma_2v_3}\,S_{v_1+\sigma_1v_2},\text{ where } \sigma_1,\sigma_2,\sigma_3\in\{1,-1\}.$$
The reflection $S_{v+\sigma w}$ takes $v$ to $-\sigma w$ so $g(v_1)=-\sigma_1\sigma_2\sigma_3\,v_1$. The map $g$ is orthogonal with determinant $-1$ and it preserves the plane of $C_{v_1}$. If $\sigma_1\sigma_2\sigma_3=-1$, then $g(v_1)=v_1$ so the restriction of $g$ to this plane has determinant $-1$ and the composition is a reflection of $C_{v_1}$. If $\sigma_1\sigma_2\sigma_3=1$, then $g(v_1)=-v_1$, the restriction has determinant $1$ and the composition is a rotation of $C_{v_1}$.

It remains to estimate the angle $\psi$ of the rotation in the case $\sigma_1\sigma_2\sigma_3=1$. The reflection $S_e$ does not change when $e$ is multiplied by $-1$. Hence $g$ does not change if we replace $v_2$ by $\sigma_1v_2$, $v_3$ by $\sigma_1\sigma_2v_3$, and all three signs by $1$. This replacement does not change the circles and the absolute value of the determinant so we can assume that $\sigma_1=\sigma_2=\sigma_3=1$.

Denote $a=v_1\cdot v_2$, $b=v_2\cdot v_3$, $c=v_3\cdot v_1$, $D=\det(v_1,v_2,v_3)$. If $x$ is orthogonal to $v_i$, then $x\cdot(v_i+v_j)=x\cdot v_j$ and
\begin{equation}\label{eq:mirror}
S_{v_i+v_j}(x)=x-\frac {x\cdot v_j} {1+v_i\cdot v_j}\,(v_i+v_j).
\end{equation}
Let $x$ be the unit vector with the direction of $v_1\times v_2$. Then $x\in C_{v_1}\cap C_{v_2}$ and $x\cdot v_3=\frac D {\sqrt{1-a^2}}$. By (\ref{eq:mirror}), $S_{v_1+v_2}(x)=x$,
$$y=S_{v_2+v_3}(x)=x-\frac {x\cdot v_3} {1+b}\,(v_2+v_3),\qquad y\cdot v_1=-\frac {(a+c)\,x\cdot v_3} {1+b},$$
$$g(x)=S_{v_3+v_1}(y)=x-\frac {x\cdot v_3} {1+b}\,(v_2+v_3)+\frac {(a+c)\,x\cdot v_3} {(1+b)(1+c)}\,(v_3+v_1).$$
The rotation takes $x$ to $g(x)$. Therefore,
$$\cos\psi=x\cdot g(x)=1-\frac {(x\cdot v_3)^2} {1+b}\left(1-\frac {a+c} {1+c}\right)=1-\frac {D^2} {(1+a)(1+b)(1+c)}.$$
Since $(1+a)(1+b)(1+c)\leq 8$, we get $2\sin^2\frac {\psi} 2=1-\cos\psi\geq\frac {D^2} 8$. Hence $\sin\frac {\psi} 2\geq \frac {|D|} 4$ and $\psi\geq 2\sin\frac {\psi} 2\geq\frac {|D|} 2$.
\end{proof}

The following lemma is the key part of the proof. To explain its role, assume that ruled arcs in $C_u$, $C_v$, and $C_w$ have pairwise close rulings. By Lemma \ref{lem:close}, there are isometries $C_u\to C_v$, $C_v\to C_w$, and $C_w\to C_u$ from Lemma \ref{lem:maps} each of which takes the center of one ruled arc to a point near the center of the next one. Then their composition takes the center $p$ of the first ruled arc to a point near $p$. The lemma shows that this is unlikely when $p$ is fixed and the vectors $v$ and $w$ are random: with high probability, all $8$ compositions move $p$ by more than Lemma \ref{lem:close} allows. As a consequence, most ruled arcs of the random construction in Section \ref{sect:proofs} do not belong to any triple of ruled arcs with pairwise close rulings. The bound of Lemma \ref{lem:close} depends on the distance $x$ from $p$ to $C_u\cap C_v$ and this is why $x$ appears in the statement.

In the proof we use the following fact several times. By the theorem of Archimedes, the area of the part of the sphere between two parallel planes is proportional to the distance between the planes. Therefore, if $e$ is a fixed non-zero vector and $w$ is a unit vector chosen uniformly at random, then $e\cdot w$ is uniformly distributed on $[-|e|,|e|]$.

\begin{lem}\label{lem:random}
There is an absolute constant $c_0$ such that the following statement holds for all sufficiently small positive $t$. Let $u$ be a fixed unit vector and $p$ be a fixed point of $C_u$. Choose unit vectors $v$ and $w$ independently and uniformly at random and denote by $x$ the spherical distance from $p$ to $C_u\cap C_v$. Then with probability at least $1-c_0\,t\log^2\frac 1 t$ we have $x\geq t$ and each of the $8$ compositions $C_u\to C_v\to C_w\to C_u$ of isometries from Lemma \ref{lem:maps} moves $p$ by more than $\frac {5t} x$.
\end{lem}

\begin{proof}
Let $c=u\cdot v$ and $y=1-|c|$. By the theorem of Archimedes, $c$ is uniformly distributed on $[-1,1]$ so $y$ is uniformly distributed on $[0,1]$. The two points of $C_u\cap C_v$ are orthogonal to the projection of $v$ to the plane of $C_u$. The direction of this projection is uniformly distributed and does not depend on $c$. Hence $x$, the spherical distance from $p$ to the closest of these two points, is uniformly distributed on $\left[0,\frac {\pi} 2\right]$ and does not depend on $y$.

Fix $v$ and consider a random $w$. With probability $1$ the vectors $u$, $v$, $w$ are linearly independent. By Lemma \ref{lem:cycle}, the compositions that are rotations move $p$ by at least
$$\frac 1 2 |\det(u,v,w)|=\frac {\sqrt{1-c^2}} 2\,|w\cdot n|\geq\frac y 2\,|w\cdot n|,$$
where $n$ is a point of $C_u\cap C_v$. Here we used that $\sqrt{1-c^2}\geq\sqrt{y}\geq y$. Since $w\cdot n$ is uniformly distributed on $[-1,1]$, the probability that this value is at most $\frac {5t} x$ is not greater than $\frac {10t} {xy}$.

Assume that a composition is a reflection and moves $p$ by at most $\frac {5t} x$. Then it has a fixed point $p'$ at distance at most $\frac {5t} {2x}$ from $p$. Consider the line through $p'$ parallel to $u$ and the lines through its two consecutive images parallel to $v$ and $w$. These three lines intersect pairwise and their directions are linearly independent so they have a common point $P'=p'+\tau' u$. All three lines are tangent to the unit sphere. Hence
$$(\tau')^2=(P'\cdot v)^2=(P'\cdot w)^2=|P'|^2-1.$$
The first equality means that $\tau'=\frac {p'\cdot v} {\pm 1 - c}$. For a fixed choice of the sign, let $\tau=\frac {p\cdot v} {\pm 1 - c}$ and $P=p+\tau u$. Then $|\tau-\tau'|\leq\frac 1 y |p-p'|$, $|P-P'|\leq\frac 2 y |p-p'|$ and, since $P'\cdot w=\pm\tau'$, one of the numbers $|P\cdot w-\tau|$ and $|P\cdot w+\tau|$ is at most $\frac 3 y |p-p'|\leq\frac {15t} {2xy}$. The value of $P\cdot w$ is uniformly distributed on $[-|P|,|P|]$ and $|P|\geq 1$ so, for each of the four choices of signs, the probability of this is not greater than $\frac {15t} {2xy}$.

Overall, for a fixed $v$, the probability that one of the compositions moves $p$ by at most $\frac {5t} x$ is not greater than $\frac {10t} {xy}+4\cdot\frac {15t} {2xy}=\frac {40t} {xy}$. If $x<t$, then the last number is greater than $1$. Therefore, the probability that the conclusion of the lemma does not hold is at most $\mathbb{E}\min\left\{1,\frac {40t} {xy}\right\}$. For $z\in(0,1)$ and independent $\xi$ and $y$ uniformly distributed on $[0,1]$,
$$\mathbb{E}\min\left\{1,\frac z {\xi y}\right\}=z\left(1+\log\frac 1 z+\frac 1 2\log^2\frac 1 z\right)$$
and the required bound follows by taking $\xi=\frac {2x} {\pi}$ and $z=\frac {80t} {\pi}$.
\end{proof}

\section{Proofs of the main theorems}\label{sect:proofs}

Both theorems follow from Proposition \ref{prop:main} below. Before stating it, we explain the construction and the plan of the proof. For a small $t$, we choose $m$ great circles independently and uniformly at random and on each of them we put about $\frac {\pi} t$ ruled arcs of length slightly smaller than $t$ whose centers divide the circle into equal parts. Ruled arcs of different circles can overlap. For the application to cylinders, we want even more: all rulings of different ruled arcs must be at distance at least $2r$ from each other for some $r$ which is not much smaller than $t$. Therefore, we consider the graph $G$ whose vertices are all these ruled arcs and whose edges connect ruled arcs with two rulings at distance less than $2r$, and look for a large independent set in $G$.

Typically, a ruled arc has two neighbors in each of the other circles, one for each of the two isometries from Lemma \ref{lem:maps}, so the average degree of $G$ is about $2m$. A greedy choice would give an independent set of about $\frac {\pi} {2t}$ ruled arcs, which is even less than the number of ruled arcs of length $t$ in one great circle. We gain a logarithmic factor because $G$ has very few triangles: by Lemma \ref{lem:random}, only a small portion of ruled arcs belong to them. After removing these ruled arcs we get a triangle-free graph and, by the theorem of Shearer \cite{S83}, it has an independent set which is larger than the greedy one by a factor of order $\log m$. Lemma \ref{lem:random} allows us to take $m$ almost as large as $t^{-1/2}$ so $\log m$ is of order $\log\frac 1 t$.

\begin{prop}\label{prop:main}
For small positive $t$, let $s(t)=\left(1-\frac 1 {\log (1/t)}\right)t$ and $r(t)=\frac t {\log^3 (1/t)}$. When $t\to 0$, there are families of at least $\left(\frac {\pi} 4-o(1)\right)\frac {\log (1/t)} t$ ruled arcs of length $s(t)$ such that the distance between any two rulings of different ruled arcs is at least $2r(t)$.
\end{prop}

\begin{proof}
Denote $L=\log\frac 1 t$, $s=s(t)$, $r=r(t)$. Let $m=\left\lfloor t^{-1/2}L^{-2}\right\rfloor$ and $Q=\left\lfloor\frac {\pi} t\right\rfloor$. We choose unit vectors $v_1,\ldots,v_m$ independently and uniformly at random. Then, for each $i$, $1\leq i\leq m$, we choose a point of $C_{v_i}$ uniformly at random and take the $Q$ points dividing $C_{v_i}$ into equal parts such that the chosen point is one of them. The choice of the point of $C_{v_i}$ does not depend on the vectors $v_j$, $j\neq i$, and on the points chosen in the other circles. We consider all ruled arcs of length $s$ with centers at these points. Let $G$ be the graph whose vertices are all $mQ$ ruled arcs and whose edges connect ruled arcs such that some of their rulings are at distance less than $2r$. We want to find a large independent set in $G$. All probabilities and expected values below are with respect to the random choice of the vectors and the points.

The spherical distance between any two centers in the same circle is at least $\frac {2\pi} Q\geq 2t$. Since $s<t$, the spherical distance between any two points of different arcs of the same circle is greater than $2t-s>t$. The rulings through such points are parallel so the distance between them is the distance between the points, which is greater than $2\sin\frac t 2$. For small $t$, this is larger than $2r$ and there are no edges between ruled arcs of the same circle.

For a ruled arc $A\subset C_{v_i}$ and $j\neq i$, denote by $x_j(A)$ the spherical distance from the center of $A$ to $C_{v_i}\cap C_{v_j}$. We call $A$ \textit{bad} if there are $j$ and $k$ such that $i$, $j$, $k$ are distinct and either $x_j(A)<t$ or one of the $8$ compositions $C_{v_i}\to C_{v_j}\to C_{v_k}\to C_{v_i}$ moves the center of $A$ by at most $\frac {5t} {x_j(A)}$. The vectors $v_j$ and $v_k$ are independent of $v_i$ and of the center of $A$ so we can use Lemma \ref{lem:random} for $u=v_i$, the center of $A$ as $p$, $v=v_j$, and $w=v_k$. Denote by $n_b$ the number of bad ruled arcs. There are $mQ$ ruled arcs and, for each of them, less than $m^2$ pairs $(j,k)$ so, by this lemma,
\begin{equation}\label{eq:bad}
\mathbb{E}\,n_b\leq mQ\cdot m^2\cdot c_0\,tL^2\leq \frac {c_0\,mQ} {L^2}.
\end{equation}

We show that each triangle in $G$ contains a bad vertex. Assume the vertices of a triangle belong to $C_{v_i}$, $C_{v_j}$, $C_{v_k}$ and are not bad. Each vertex of the triangle defines two spherical distances from its center to the intersection points with the other two circles. Without loss of generality, the smallest of these six distances is $x=x_j(A)$ for the vertex $A\subset C_{v_i}$. We go around the triangle from $C_{v_i}$ to $C_{v_j}$, then to $C_{v_k}$, and back to $C_{v_i}$, and use Lemma \ref{lem:close} for each edge. This way we get a composition of isometries that moves the center of $A$ by at most
$$3\left(s+\frac {20r} x\right)\leq 3t+\frac {60r} x\leq\frac {5t} x,$$
where the last inequality holds for small $t$ because $x\leq\frac {\pi} 2$. This means that $A$ is bad and we get a contradiction.

Now we estimate the number of edges. Assume $A\subset C_{v_i}$ is not bad, $j\neq i$, and $x=x_j(A)$. By Lemma \ref{lem:close}, the centers of all neighbors of $A$ in $C_{v_j}$ are at distance less than $s+\frac {20r} x$ from one of two points. If $x\geq\frac {20} {L^2}$, then $s+\frac {20r} x\leq t$ and there are at most two such neighbors because the distances between the centers in $C_{v_j}$ are at least $2t$. If $t\leq x<\frac {20} {L^2}$, then there are at most $2\left(2+\frac {20r} {xt}\right)=4+\frac {40} {xL^3}$ such neighbors. As in the proof of Lemma \ref{lem:random}, $x$ is uniformly distributed on $\left[0,\frac {\pi} 2\right]$. Hence the expected number of neighbors of $A$ in $C_{v_j}$, where we count $0$ if $A$ is bad, is at most
$$2+\frac 2 {\pi}\int\limits_t^{20/L^2}\left(4+\frac {40} {xL^3}\right)dx=2+O(L^{-2}).$$
Denote by $n_e$ the number of edges between vertices that are not bad. In the sum of the numbers of neighbors of $A$ in $C_{v_j}$, counted as above, over all $mQ$ ruled arcs $A$ and all $j\neq i$, each such edge is counted twice. Therefore,
\begin{equation}\label{eq:edges}
\mathbb{E}\,n_e\leq\frac 1 2\cdot mQ\cdot m\cdot\left(2+O(L^{-2})\right)=\left(1+O(L^{-2})\right)m^2Q.
\end{equation}

By (\ref{eq:bad}) and (\ref{eq:edges}),
$$\mathbb{E}\left(\frac {n_e} {m^2Q}+L\,\frac {n_b} {mQ}\right)\leq 1+O(L^{-2})+\frac {c_0} L=1+O(L^{-1}).$$
Fix the vectors $v_1,\ldots,v_m$ and the points on the circles $C_{v_1},\ldots,C_{v_m}$ for which the value of $\frac {n_e} {m^2Q}+L\,\frac {n_b} {mQ}$ does not exceed its expectation. Both terms of this sum are non-negative so each of them is at most $1+O(L^{-1})$. Hence $n_e\leq (1+o(1))\,m^2Q$ and $n_b\leq (1+o(1))\,\frac {mQ} L=o(mQ)$. After removing all bad vertices, we get a triangle-free graph with $mQ-n_b=(1+o(1))\,mQ$ vertices and $n_e$ edges so its average degree is at most $(2+o(1))\,m$.

Shearer \cite{S83} proved that any triangle-free graph with $V$ vertices and average degree $d$ has an independent set of size at least $Vf(d)$, where $f(d)=\frac {d\log d-d+1} {(d-1)^2}$. The function $f$ is decreasing and $f(d)\sim\frac {\log d} d$ when $d\to\infty$. Since $\log m=\left(\frac 1 2+o(1)\right)L$, we get an independent set of size at least
$$(1+o(1))\,mQ\cdot\frac {\log m} {2m}=(1+o(1))\,\frac {\pi} t\cdot\frac L 4=\left(\frac {\pi} 4+o(1)\right)\frac L t,$$
which is the required bound.
\end{proof}

\begin{proof}[Proof of Theorem \ref{thm:arcs}]
The families from Proposition \ref{prop:main} are packings of ruled arcs of length $s(t)$. Since $s(t)\sim t$, $\log\frac 1 {s(t)}\sim\log\frac 1 t$, and $s(t)$ is a continuous function of $t$, we get the required bound for all sufficiently small lengths.
\end{proof}

\begin{proof}[Proof of Theorem \ref{thm:cylinders}]
For a sufficiently small positive $t$, take a family of $K$ ruled arcs from Proposition \ref{prop:main} and let $s=s(t)$, $r=r(t)$. The distance between any two rulings of different ruled arcs is at least $2r>\frac {2r} {1+r}$ and $s<\pi<2\pi-2\alpha(r)$. By Lemma \ref{lem:sampling}, $\mathcal{N}(r)\geq K\left(1+\left\lfloor\frac s {2\alpha(r)}\right\rfloor\right)>\frac {sK} {2r}$, where we used that $\alpha(r)<r$. Hence
$$r\,\mathcal{N}(r)>\frac {sK} 2\geq\left(\frac {\pi} 8+o(1)\right)\log\frac 1 t=\left(\frac {\pi} 8+o(1)\right)\log\frac 1 r,$$
where the last equality holds because $\log\frac 1 r=\log\frac 1 t+3\log\log\frac 1 t$. Since $r(t)$ is a continuous function of $t$ and $r(t)\to 0$ when $t\to 0$, all sufficiently small values of $r$ are covered and we get the bound for $\mathcal{N}(r)$. The bound for $R_N$ has the same constant by the last part of Corollary \ref{cor:growth}.
\end{proof}

\section*{Note on related work}

The results of this paper were obtained before the manuscript \cite{VL26} appeared on GitHub. We became aware of \cite{VL26} only right before making this preprint public, and the references to it were added at that moment. The proofs in this paper do not depend on \cite{VL26}.

\section*{Acknowledgments}

Alexey Glazyrin was partially supported by the NSF grant DMS-2349063 and the Simons Foundation's Travel Support for Mathematicians program.

\section*{AI statement}
The paper was written with the assistance of Claude Fable and ChatGPT Astra. The connection between packings of cylinders and ruled arcs was discovered by the author. ChatGPT Astra suggested using triangle-free constructions and applying Shearer's theorem. Lemma \ref{lem:random} and the probabilistic construction of Section \ref{sect:proofs} are due to Claude Fable. The figures were generated with code written by Claude Fable. The initial draft of the text was written by AI using the author's writing style. Then the paper was carefully read and edited by the author. The author takes full responsibility for the contents of this paper.

\end{document}